\documentclass[11pt,reqno,a4paper]{amsart}

\usepackage[left=2.2cm, right=2.2cm, top=2.1cm, bottom=2.3cm]{geometry}
\usepackage{setspace}
\usepackage{needspace}
\usepackage[utf8]{inputenc}
\usepackage[T1]{fontenc}
\usepackage{lmodern}
\usepackage{amsmath,amssymb,amsthm}

\newcommand{\red}{r}
\newcommand{\blue}{b}
\newcommand{\green}{g}
\usepackage{tikz}
\definecolor{costTeal}{HTML}{176B73}
\definecolor{archiveRed}{HTML}{B64046}
\definecolor{archiveGreen}{HTML}{34804E} 
\definecolor{archiveBlue}{HTML}{375FA6}
\definecolor{figInk}{HTML}{263540}
\usetikzlibrary{calc}

\newcommand{\vegaBaseCoordinates}{%
  \foreach \vhIndex in {0,...,4}{%
    \pgfmathsetmacro{\vhAngle}{90-72*\vhIndex}
    \coordinate (p\vhIndex) at ({.92*2.85*cos(\vhAngle)},{2.85*sin(\vhAngle)});
  }
  \def\vhCubeStep{.51}
  \pgfmathsetmacro{\vhCubeWidth}{sqrt(6)*\vhCubeStep}
  \coordinate (xb) at (0,{3*\vhCubeStep});
  \coordinate (yb) at (0,{-3*\vhCubeStep});
  \coordinate (yr) at (\vhCubeWidth,\vhCubeStep);
  \coordinate (yg) at (-\vhCubeWidth,\vhCubeStep);
  \coordinate (xg) at (\vhCubeWidth,-\vhCubeStep);
  \coordinate (xr) at (-\vhCubeWidth,-\vhCubeStep);
  \coordinate (x) at (0,\vhCubeStep);
  \coordinate (y) at (0,-\vhCubeStep);
}

\newcommand{\vegaBaseBorderBend}{1.36}
\newcommand{\vegaBaseBorderNormal}[2]{90-36*(#1+#2)+180*(abs(#1-#2)>2)}
\newcommand{\vegaBaseBendX}[2]{.92*\vegaBaseBorderBend*cos(\vegaBaseBorderNormal{#1}{#2})}
\newcommand{\vegaBaseBendY}[2]{\vegaBaseBorderBend*sin(\vegaBaseBorderNormal{#1}{#2})}
\newcommand{\vegaBaseBorderPath}[2]{%
  (p#1) .. controls ($(p#1)!.3333!(p#2)+({\vegaBaseBendX{#1}{#2}},{\vegaBaseBendY{#1}{#2}})$)
                and ($(p#1)!.6667!(p#2)+({\vegaBaseBendX{#1}{#2}},{\vegaBaseBendY{#1}{#2}})$) .. (p#2)%
}

\newcommand{\vegaBaseBorderEdges}[2]{%
  \draw[#1] \vegaBaseBorderPath{3}{1} \vegaBaseBorderPath{1}{4}
           \vegaBaseBorderPath{4}{2};
  \ifnum#2=0\relax
    \draw[#1] \vegaBaseBorderPath{2}{0} \vegaBaseBorderPath{0}{3};
  \fi
}

\newcommand{\vegaBaseOuterEdges}[2]{%
  \draw[#1] (xb)--(yr)--(xg)--(yb)--(xr)--(yg)--cycle (xb)--(x)--(xr) (x)--(xg);
  \ifnum#2=0\relax
    \draw[#1] (yb)--(y)--(yg) (y)--(yr) (x)--(y);
  \fi
}

\ExplSyntaxOn
\newcommand{\vegaBaseIfLabelListed}[2]{%
  \exp_args:Nne \clist_if_in:nnT {#1} {#2}%
}
\ExplSyntaxOff

\newcommand{\vegaBaseLabelsFor}[1]{%
  \foreach \vhName/\vhPrint/\vhAnchor/\vhXShift/\vhYShift in
    {p1/r_1/west/3pt/-2pt,p2/b_0/south/0pt/-16pt,
     p3/b_1/south/0pt/-16pt,p4/g_0/east/-3pt/-2pt,
     p0/r_0/north/0pt/16pt,
     xb/x_{\blue}/west/2pt/0pt,yg/y_{\green}/south/1pt/2pt,yr/y_{\red}/south/0pt/2pt,
     xr/x_{\red}/base/0pt/-8pt,xg/x_{\green}/base/0pt/-8pt,yb/y_{\blue}/west/2pt/0pt,
     y/y/west/2pt/0pt,x/x/west/2pt/0pt}{%
    \vegaBaseIfLabelListed{#1}{\vhName}{%
      \node[vega label,anchor=\vhAnchor]
        at ([xshift=\vhXShift,yshift=\vhYShift]\vhName) {$\vhPrint$};
    }%
  }%
}

\newcommand{\vegaBaseLabels}[2]{%
  \vegaBaseLabelsFor{p1,p2,p3,p4,xr,yg,yb,xb,xg,yr,x}%
  \ifnum#2=0\relax \vegaBaseLabelsFor{p0}\fi
  \ifnum#1=0\relax \vegaBaseLabelsFor{y}\fi
}

\newcommand{\vegaBaseVertices}[3]{%
  \foreach \vhName/\vhColour in
    {xr/archiveRed,yr/archiveRed,xb/archiveBlue,yb/archiveBlue,xg/archiveGreen,yg/archiveGreen,
     p1/archiveRed,p2/archiveBlue,p3/archiveBlue,p4/archiveGreen,x/figInk}
    \node[#3,draw=\vhColour,fill=\vhColour] at (\vhName) {};
  \ifnum#1=0\relax
    \node[#3,draw=figInk,fill=figInk] at (y) {};
  \fi
  \ifnum#2=0\relax
    \node[#3,draw=archiveRed,fill=archiveRed] at (p0) {};
  \fi
}
\newcommand{\vegaCompactPanel}[4]{%
  \begin{scope}[xshift=#4cm]
    \vegaBaseCoordinates
    \vegaBaseBorderEdges{edge}{#2}
    \vegaBaseOuterEdges{edge}{#1}
    \vegaBaseVertices{#1}{#2}{dot}
    \vegaBaseLabelsFor{p2,p3,xr,yg,yb,xb,xg,yr,x}%
    \ifnum#1=0\relax \vegaBaseLabelsFor{y}\fi
    \ifnum#2=0\relax \vegaBaseLabelsFor{p0}\fi
    \node[vega label,anchor=north east]
      at ([xshift=3pt,yshift=-2.5pt]p4) {$g_0$};
    \node[vega label,anchor=north west]
      at ([xshift=-3pt,yshift=-2.5pt]p1) {$r_1$};
    \node[font=\small,anchor=base,inner sep=0pt]
      at (0,-4.02) {$#3$};
  \end{scope}%
}
\newcommand{\vegaFourInnerControls}[2]{%
  \pgfmathtruncatemacro{\vhRoute}{#1+#2-5}
  \ifcase\vhRoute\relax
    \def\vhBendA{.18}\def\vhBendB{.18}% 0--5
  \or
    \def\vhBendA{.18}\def\vhBendB{.18}% 0--6
  \or
    \def\vhBendA{.26}\def\vhBendB{-.10}% 1--6
  \or
    \def\vhBendA{.40}\def\vhBendB{-.02}% 1--7
  \or
    \def\vhBendA{.32}\def\vhBendB{.35}% 2--7
  \or
    \def\vhBendA{.45}\def\vhBendB{.37}% 2--8
  \or
    \def\vhBendA{.58}\def\vhBendB{.58}% 3--8
  \or
    \def\vhBendA{.37}\def\vhBendB{.45}% 3--9
  \or
    \def\vhBendA{.35}\def\vhBendB{.32}% 4--9
  \or
    \def\vhBendA{-.02}\def\vhBendB{.40}% 4--10
  \or
    \def\vhBendA{-.10}\def\vhBendB{.26}% 5--10
  \fi
}
\newcommand{\vegaFourBorderEdge}[2]{%
  \pgfmathsetmacro{\vhNormal}{90-180*(#1+#2)/11+180*(abs(#1-#2)>5.5)}
  \pgfmathtruncatemacro{\vhDistance}{min(abs(#1-#2),11-abs(#1-#2))}
  \def\vhBendA{1.36}\def\vhBendB{1.36}% unchanged outer arcs
  \ifnum\vhDistance=5\relax
    \vegaFourInnerControls{#1}{#2}% nearly straight inner edges
  \fi
  \pgfmathsetmacro{\vhNormalX}{.92*cos(\vhNormal)}
  \pgfmathsetmacro{\vhNormalY}{sin(\vhNormal)}
  \draw[border edge]
    (p#1) .. controls
      ($(p#1)!.3333!(p#2)+({\vhBendA*\vhNormalX},{\vhBendA*\vhNormalY})$) and
      ($(p#1)!.6667!(p#2)+({\vhBendB*\vhNormalX},{\vhBendB*\vhNormalY})$) .. (p#2);
}
\newcommand{\vegaCompactFourPanel}[4]{%
  \begin{scope}[xshift=#4cm]
    \vegaBaseCoordinates
    \foreach \vhIndex in {0,...,10}{%
      \pgfmathsetmacro{\vhAngle}{90-360*\vhIndex/11}
      \coordinate (p\vhIndex)
        at ({.92*2.85*cos(\vhAngle)},{2.85*sin(\vhAngle)});
      \coordinate (label\vhIndex)
        at ({.92*3.21*cos(\vhAngle)},{3.38*sin(\vhAngle)});
    }
    \foreach \vhFrom in {#2,...,10}{%
      \foreach \vhStep in {4,...,7}{%
        \pgfmathtruncatemacro{\vhTo}{mod(\vhFrom+\vhStep,11)}
        \ifnum\vhFrom<\vhTo\relax
          \vegaFourBorderEdge{\vhFrom}{\vhTo}
        \fi
      }
    }
    \vegaBaseOuterEdges{edge,preaction={draw=white,line width=1.8pt}}{#1}
    \foreach \vhName/\vhColour in
      {xr/archiveRed,yr/archiveRed,xb/archiveBlue,yb/archiveBlue,
       xg/archiveGreen,yg/archiveGreen,x/figInk}{%
      \node[dot,draw=\vhColour,fill=\vhColour] at (\vhName) {};
    }
    \ifnum#1=0\relax
      \node[dot,draw=figInk,fill=figInk] at (y) {};
    \fi
    \foreach \vhIndex in {#2,...,10}{%
      \ifnum\vhIndex<4\relax
        \def\vhColour{archiveRed}
        \def\vhLabelLetter{r}
        \pgfmathtruncatemacro{\vhLabelIndex}{\vhIndex}
      \else\ifnum\vhIndex<8\relax
        \def\vhColour{archiveBlue}
        \def\vhLabelLetter{b}
        \pgfmathtruncatemacro{\vhLabelIndex}{\vhIndex-4}
      \else
        \def\vhColour{archiveGreen}
        \def\vhLabelLetter{g}
        \pgfmathtruncatemacro{\vhLabelIndex}{\vhIndex-8}
      \fi\fi
      \node[dot,draw=\vhColour,fill=\vhColour] at (p\vhIndex) {};
      \ifnum\vhIndex=3\relax
        \node[vega label,anchor=west] at ([xshift=2pt]p3)
          {$\vhLabelLetter_{\vhLabelIndex}$};
      \else\ifnum\vhIndex=8\relax
        \node[vega label,anchor=east] at ([xshift=-2pt]p8)
          {$\vhLabelLetter_{\vhLabelIndex}$};
      \else
        \node[inner sep=.2pt] at (label\vhIndex)
          {$\vhLabelLetter_{\vhLabelIndex}$};
      \fi\fi
    }
    \vegaBaseLabelsFor{xr,yg,yb,xb,xg,yr,x}%
    \ifnum#1=0\relax \vegaBaseLabelsFor{y}\fi
    \node[font=\small,anchor=base,inner sep=0pt]
      at (0,-4.02) {$#3$};
  \end{scope}%
}
\definecolor{vhSelection}{HTML}{D2E8EA}
\definecolor{vhOutline}{HTML}{548994}
\colorlet{vh-xr}{archiveRed}
\colorlet{vh-yr}{archiveRed}
\colorlet{vh-p0}{archiveRed}
\colorlet{vh-p1}{archiveRed}
\colorlet{vh-xb}{archiveBlue}
\colorlet{vh-yb}{archiveBlue}
\colorlet{vh-p2}{archiveBlue}
\colorlet{vh-p3}{archiveBlue}
\colorlet{vh-xg}{archiveGreen}
\colorlet{vh-yg}{archiveGreen}
\colorlet{vh-p4}{archiveGreen}
\colorlet{vh-x}{figInk}
\colorlet{vh-y}{figInk}
\colorlet{vhMutedOutline}{black!34}

\newcommand{\vhFullRadius}{3.2pt}
\newcommand{\vhChoiceRadius}{3.2pt}
\newcommand{\vhDotRadius}{1.45pt}
\newcommand{\vhOptionalRadius}{3.2pt}

\newcommand{\vegaClassMarkerSizes}{%
  \def\vhFullRadius{4.8pt}%
  \def\vhChoiceRadius{3.85pt}%
  \def\vhDotRadius{1.8pt}%
  \def\vhOptionalRadius{3.45pt}%
}

\newcommand{\vegaHalfMark}[3]{%
  \begin{scope}[shift={(#1)}]
    \ifcase#3\relax
      \filldraw[fill=black!8,draw=vhMutedOutline,line width=.55pt] (0,0) circle[radius=2.65pt];
    \or
      \fill[#2] (0,0) circle[radius=\vhFullRadius];
    \or
      \filldraw[white,draw=#2,line width=.65pt] (0,0) circle[radius=\vhChoiceRadius];
      \fill[#2] (0,0) circle[radius=\vhDotRadius];
    \or
      \filldraw[white,draw=#2,line width=.65pt] (0,0) circle[radius=\vhOptionalRadius];
    \fi
  \end{scope}%
}

\newcommand{\vegaHalfMarks}[2]{%
  \if\relax\detokenize{#2}\relax\else
    \foreach \vhName in {#2}{\vegaHalfMark{\vhName}{vh-\vhName}{#1}}%
  \fi
}

\newcommand{\vegaHalfHalos}[3]{%
  \if\relax\detokenize{#3}\relax\else
    \foreach \vhName in {#3}{\fill[#1] (\vhName) circle[radius=#2];}%
  \fi
}

\newcommand{\vegaHalfLayer}[6]{%
  \vegaHalfHalos{#1}{#2}{#4}%
  \vegaHalfHalos{#1}{#2}{#5}%
  \if\relax\detokenize{#6}\relax\else
    \draw[#1,line width=#3,line cap=round] #6;
  \fi
}

\newcommand{\vegaHalfOptionalHalos}[1]{%
  \if\relax\detokenize{#1}\relax\else
    \foreach \vhName in {#1}{%
      \def\vhLeftLabel{p4}%
      \def\vhUpperLabel{x}%
      \def\vhLowerLabel{y}%
      \def\vhBorderTop{p0}%
      \def\vhBorderLowerLeft{p3}%
      \def\vhBorderLowerRight{p2}%
      \def\vhRotation{0}%
      \def\vhGap{28}%
      \ifx\vhName\vhLeftLabel\def\vhRotation{180}\fi
      \ifx\vhName\vhUpperLabel\def\vhRotation{45}\fi
      \ifx\vhName\vhLowerLabel\def\vhRotation{-45}\fi
      \ifx\vhName\vhBorderTop\def\vhRotation{90}\def\vhGap{42}\fi
      \ifx\vhName\vhBorderLowerLeft\def\vhRotation{-90}\def\vhGap{42}\fi
      \ifx\vhName\vhBorderLowerRight\def\vhRotation{-90}\def\vhGap{42}\fi
      \begin{scope}[shift={(\vhName)},rotate=\vhRotation]
        \draw[vhOutline,line width=.65pt,densely dashed]
          (\vhGap:5.55pt) arc[start angle=\vhGap,end angle={360-\vhGap},radius=5.55pt];
      \end{scope}%
    }%
  \fi
}

\newcommand{\vegaHalfClassLabels}[1]{%
  \foreach \vhName/\vhPrint/\vhAnchor/\vhXShift/\vhYShift in
    {p1/r_1/west/6.5pt/0pt,p4/g_0/east/-6.5pt/0pt,
     p2/b_0/north/0pt/-6.5pt,p3/b_1/north/0pt/-6.5pt,
     xb/x_{\blue}/east/-7pt/0pt,yb/y_{\blue}/north/0pt/-6.5pt,
     yg/y_{\green}/south/-1.5pt/6.5pt,yr/y_{\red}/south/1.5pt/6.5pt,
     xr/x_{\red}/north/-1.5pt/-6.5pt,xg/x_{\green}/north/1.5pt/-6.5pt,
     x/x/west/7.5pt/1.4pt,y/y/west/7.5pt/-1.4pt}{%
    \vegaBaseIfLabelListed{#1}{\vhName}{%
      \node[anchor=\vhAnchor,inner sep=.5pt,outer sep=0pt,fill=white]
        at ([xshift=\vhXShift,yshift=\vhYShift]\vhName) {$V_{\vhPrint}$};%
    }%
  }%
}

\newcommand{\vegaHalfBorderLabels}{%
  \begin{scope}[line width=.55pt,line cap=round,line join=round,
      every node/.style={font=\scriptsize,inner sep=1pt,outer sep=0pt}]
    \draw[archiveRed!85!black]
      ($(p0)+(.31,.38)$) -- ($(p0)+(.49,.61)$)
      -- coordinate[midway] (redBorderLabel) ($(p1)+(.49,.61)$)
      -- ($(p1)+(.31,.38)$);
    \node[archiveRed!85!black,anchor=south west]
      at ([xshift=1pt,yshift=1pt]redBorderLabel) {$V_R$};
    \draw[archiveBlue!85!black] ($(p3)+(0,-.48)$) -- ($(p3)+(0,-.70)$)
      -- coordinate[midway] (blueBorderLabel) ($(p2)+(0,-.70)$)
      -- ($(p2)+(0,-.48)$);
    \node[archiveBlue!85!black,anchor=north]
      at ([yshift=-1pt]blueBorderLabel) {$V_B$};
    \draw[archiveGreen!85!black] ($(p4)+(-.46,0)$) -- ($(p4)+(-.82,0)$)
      node[left] {$V_G$};
  \end{scope}%
}

\newcommand{\vegaHalfPanel}[8]{%
  \begin{tikzpicture}[
      x=.62cm,y=.58cm, font=\scriptsize, text=figInk,
      edge/.style={draw=black!20,line width=.43pt,line cap=round},
      highlighted edge/.style={draw=vhSelection,line width=2.8pt,line cap=round},
      optional edge/.style={draw=vhOutline,line width=.85pt,line cap=round,
                            dash pattern=on 1.8pt off 1.75pt},
      marked edge/.style={draw=figInk!50,line width=.55pt,line cap=round,preaction={highlighted edge}},
      vega label/.style={inner sep=.25pt,outer sep=5.25pt}]
    \ifnum#3=2\relax \tikzset{x=.81cm}\fi
    \path[use as bounding box] (-3.18,-3.42) rectangle (3.18,3.42);
    \vegaBaseCoordinates

    \vegaHalfLayer{vhOutline}{4.54pt}{8pt}{#4}{#5}{#8}
    \vegaHalfLayer{vhSelection}{4.16pt}{7pt}{#4}{#5}{#8}
    \ifnum#3=2\relax
      \vegaHalfHalos{vhOutline}{5.65pt}{#4}%
      \vegaHalfHalos{vhSelection}{5.23pt}{#4}%
    \fi
    \vegaHalfOptionalHalos{#6}
    \vegaBaseBorderEdges{edge}{#2}%
    \vegaBaseOuterEdges{edge}{#1}%
    #7%

    \vegaHalfMarks{0}{xr,xb,xg,yr,yb,yg,x}
    \ifnum#1=0\relax \vegaHalfMarks{0}{y}\fi
    \vegaHalfMarks{0}{p1,p2,p3,p4}
    \ifnum#2=0\relax \vegaHalfMarks{0}{p0}\fi
    \vegaHalfMarks{1}{#4}
    \vegaHalfMarks{2}{#5}
    \vegaHalfMarks{3}{#6}
    \ifcase#3\relax
      \vegaBaseLabelsFor{#4,#5,#6}%
    \or
      \vegaHalfBorderLabels
    \or
      \vegaHalfClassLabels{#4,#5,#6}%
    \fi
  \end{tikzpicture}%
}

\newcommand{\vegaHalfKey}[2]{%
  \tikz[baseline=-.55ex]{%
    \coordinate (key) at (0,0);
    \ifnum#1=3\relax
      \draw[vhOutline,densely dashed,line width=.65pt] (0,0) circle[radius=5.2pt];
    \else
      \ifnum#1=1\relax
        \vegaHalfHalos{vhOutline}{5.65pt}{key}%
        \vegaHalfHalos{vhSelection}{5.23pt}{key}%
      \else
        \vegaHalfHalos{vhOutline}{4.54pt}{key}%
        \vegaHalfHalos{vhSelection}{4.16pt}{key}%
      \fi
    \fi
    \vegaHalfMark{key}{figInk}{#1}%
  }\, #2%
}
\newcommand{\vegaHalfLegend}{%
  \par\bigskip
  {\footnotesize\vegaClassMarkerSizes
    \vegaHalfKey{1}{whole class}\quad
    \vegaHalfKey{2}{choose from these classes}\quad
    \vegaHalfKey{3}{used if needed}\par}%
}
\newcommand{\grotzschColumnEdges}{%
  \foreach \j in {0,...,4}{
    \coordinate (u\j) at (0,{2-\j});
    \coordinate (w\j) at (2.05,{2-\j});
  }
  \coordinate (z) at (4.15,0);
  \draw[edge] (u0)--(u1)--(u2)--(u3)--(u4)
    .. controls (-1.07,-1.25) and (-1.07,1.25) .. (u0);
  \foreach \j/\prev/\next in {0/4/1,1/0/2,2/1/3,3/2/4,4/3/0}{
    \draw[edge] (u\prev)--(w\j)--(u\next) (w\j)--(z);
  }%
}

\newcommand{\vegaHalfColourFigure}{%
  \begin{figure}[!htbp]
    \centering
    \vegaClassMarkerSizes
    \begin{tabular}{@{}c@{\hspace{.7cm}}c@{}}
      \vegaHalfPanel{0}{0}{2}{p2,p3}{xr,xg,yr,yg}{}%
        {\draw[marked edge] (xr)--(yg) (xg)--(yr);}{} &
      \vegaHalfPanel{0}{0}{2}{p2,p3,xr,xg,yr,yg}{}{x,y}%
        {\draw[optional edge] (xr)--(x)--(xg) (yg)--(y)--(yr) (x)--(y);
         \draw[marked edge] (xr)--(yg) (xg)--(yr);}{} \\
      $m\le c$ & $m>c$
    \end{tabular}
    \vegaHalfLegend
    \caption{Completing the blue border. Dashed edges may contribute.}
    \label{fig:half-colour}
  \end{figure}%
}

\usepackage[hidelinks]{hyperref}

\hypersetup{pdftitle={Sparse halves above one third},
  pdfauthor={César Bispo, Walner Mendonça, Guilherme Oliveira Mota},
  pdfkeywords={sparse halves, triangle-free graphs, Vega graphs, local density}}
\newtheorem{theorem}{Theorem}[section]
\newtheorem{lemma}[theorem]{Lemma}
\newtheorem{proposition}[theorem]{Proposition}
\newtheorem{fact}[theorem]{Fact}
\newtheorem{corollary}[theorem]{Corollary}
\numberwithin{equation}{section}
\newcommand{\Vega}{\Upsilon}
\newcommand{\completioncase}[1]{Proposition~\ref{cor:matching}\textup{(\ref{#1})}}

\begin{document}

\pagestyle{plain}
\thispagestyle{empty}
\footskip=30pt
\onehalfspacing

\title[Sparse halves above one third]{Sparse halves above one third}
\author[C. Bispo]{César Bispo}
\author[W. Mendonça]{Walner Mendonça}
\author[G. O. Mota]{Guilherme Oliveira Mota}
\address[C. Bispo and G. O. Mota]{Instituto de Matemática, Estatística e Ciência da Computação, Universidade de São Paulo, São Paulo, Brazil}
\email{cesar.bispo@ime.usp.br, mota@ime.usp.br}
\address[W. Mendonça]{Departamento de Matemática, Universidade Federal do Ceará, Fortaleza, Brazil} 
\email{walner@mat.ufc.br}
\thanks{\ \\C.~Bispo was supported by CAPES (88887.015387/2024-00).\\
W.~Mendonça was supported by CNPq (grant 312935/2025-0) and FAPESB (Universal
012/2022, APP0044/2023). \\G.~O.~Mota was supported by CNPq (315916/2023-0,
420838/2025-2) and FAPESP (2023/03167-5, 2024/13859-4).}

\begin{abstract}
Erdős conjectured that every triangle-free $n$-vertex graph contains $\lfloor
n/2\rfloor$ vertices spanning at most $n^2/50$ edges. We prove this for graphs
with minimum degree greater than $n/3$.

\end{abstract} 
\maketitle

\section{Introduction}\label{thm:mainsec}

A \emph{sparse half} of a graph on $n$ vertices is a set of $\lfloor n/2\rfloor$
vertices spanning at most $n^2/50$ edges. In 1975 Erdős~\cite[Problem~25]{Erdos}
asked whether every triangle-free graph contains a sparse half. The coefficient
$1/50$ is sharp, as witnessed by balanced blow-ups of the pentagon and of the
Petersen graph. A \emph{blow-up} replaces each vertex $v$ of the base graph by a
non-empty independent set $V_v$, the \emph{class} of~$v$, and each edge by all
edges between the corresponding classes.

For arbitrary triangle-free graphs $H$ on $n$ vertices, Erd\H{o}s, Faudree,
Rousseau and Schelp~\cite{EFRS} proved that there is a set of $\lfloor
n/2\rfloor$ vertices spanning at most $n^2/30$ edges, which was improved
to~$n^2/36$ by Krivelevich~\cite{Krivelevich} and subsequently to $27n^2/1024$
by Razborov~\cite{Razborov}. The conjecture has also been verified under degree
and density conditions: Keevash and Sudakov~\cite{KS} showed that~$H$ contains a
sparse half if either $e(H) \leq n^2/12$ or $e(H) \geq n^2/5$, which was
extended by Norin and Yepremyan~\cite{NY} who showed that, for some
$\varepsilon>0$, if $e(H) \geq (1/5-\varepsilon)n^2$ or $\delta(H) \geq 5n/14$
then $H$ contains a sparse half. Bedenknecht, Reiher, Schacht and the last
author~\cite[Theorem~1.2]{BMRS} confirmed the conjecture for all graphs
homomorphic to an Andr\'asfai graph, which, in view of a result of
Jin~\cite{Jin}, includes every triangle-free graph $H$ with $\delta(H)>10n/29$.
They also proved the case $\delta(H)>n/3$ and $\chi(H)\le3$~\cite[Corollary~1.3(b)]{BMRS}. We prove that $\delta(H)>n/3$ suffices.

\begin{theorem}\label{thm:general}
Every $n$-vertex triangle-free graph $H$ with $\delta(H)>n/3$ contains a sparse half.
\end{theorem}

Note that extending the graph $H$ to a maximal triangle-free graph on the same
vertex set does not decrease the minimum degree and any sparse half in the
extension is also sparse in $H$. By results of Chen, Jin and Koh~\cite{CJK} and
Brandt and Thomass\'e~\cite{BT} (see also~\cite{LPR,LPRstrong}), every such
maximal graph is a blow-up of an Andr\'asfai graph or a Vega graph, defined in
the next section. The Andr\'asfai case follows from~\cite[Theorem~1.2]{BMRS}.
The following theorem settles the Vega case and is our main result.

\begin{theorem}\label{thm:main} Every $n$-vertex blow-up $H$ of a Vega graph
with $\delta(H)>n/3$ contains a sparse half.
\end{theorem}

Our proof for Vega graphs builds on earlier work of the authors, including
C{\'e}sar Bispo's master's dissertation~\cite{Bispo} and a vertex-deletion
approach announced in~\cite{LAWCG}. Section~\ref{sec:vega} defines the Vega
graphs, and Section~\ref{sec:overview} outlines the proof.
Section~\ref{sec:choose} gives two constructions for a sparse half. In
Section~\ref{sec:large} we choose between them according to the index and the
base graph. We close with a discussion about open questions and with a description of how we used AI to refine arguments and help with the preparation of this paper.

\section{Vega graphs}\label{sec:vega}

Given an integer $i\ge1$, the \emph{Andr\'asfai graph} $\Gamma_i$ has vertex set
$R\cup B\cup G$, where $R,B,G$ are, respectively, the red, blue and green
\emph{colour classes} of $\Gamma_i$, with $R=\{r_0,\dots,r_{i-1}\}$,
$B=\{b_0,\dots,b_{i-1}\}$ and $G=\{g_0,\dots,g_{i-2}\}$. When $i=1$, take
$G=\varnothing$, so $\Gamma_1=K_2$. For each colour $j\in\{r,b,g\}$ we denote by
$J\in\{R,B,G\}$ the corresponding set in the Andrásfai graph $\Gamma_i$. These
colour classes are independent and for any $r_j\in R$, $b_k\in B$ and $g_\ell
\in G$, the edge set of $\Gamma_i$ satisfies the following rules:~$r_jb_k\in E(\Gamma_i)\iff j\le k$, $b_kg_\ell\in
E(\Gamma_i)\iff k\le \ell$ and $g_\ell r_j\in E(\Gamma_i)\iff \ell < j$.

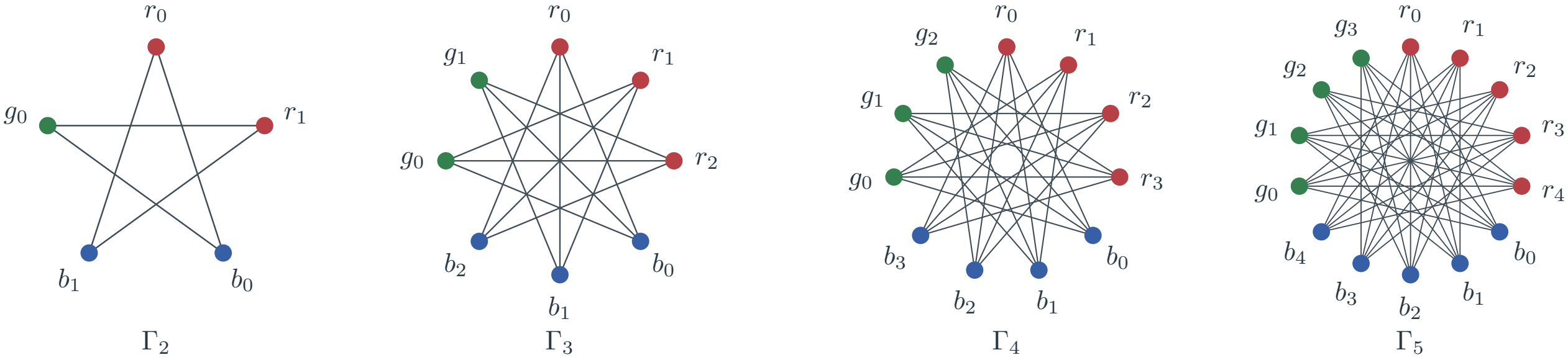
\begin{figure}[htbp]
\centering
\scalebox{0.82}{%
\begin{tikzpicture}[font=\small,text=figInk,trim left=-10cm,trim right=10cm]
  \foreach \indexI/\offset/\stroke in {2/-8.14/.57,3/-2.90/.53,4/2.90/.48,5/8.14/.43}{
    \begin{scope}[xshift=\offset cm]
      \pgfmathtruncatemacro{\vertexCount}{3*\indexI-1}
      \pgfmathtruncatemacro{\lastVertex}{\vertexCount-1}
      \pgfmathtruncatemacro{\lastStep}{2*\indexI-1}
      \foreach \j in {0,...,\lastVertex}{
        \pgfmathsetmacro{\vertexAngle}{90-360*\j/\vertexCount}
        \coordinate (v\j) at (\vertexAngle:1.48);
        \coordinate (label\j) at (\vertexAngle:1.91);
      }
      \foreach \j in {0,...,\lastVertex}{
        \foreach \step in {\indexI,...,\lastStep}{
          \pgfmathtruncatemacro{\other}{mod(\j+\step,\vertexCount)}
          \ifnum\j<\other\relax
            \draw[figInk!88,line width=\stroke pt] (v\j)--(v\other);
          \fi
        }
      }
      \foreach \j in {0,...,\lastVertex}{
        \ifnum\j<\indexI\relax
          \def\vertexColour{archiveRed}
          \def\vertexLetter{r}
          \pgfmathtruncatemacro{\vertexLocalIndex}{\j}
        \else\ifnum\j>\lastStep\relax
          \def\vertexColour{archiveGreen}
          \def\vertexLetter{g}
          \pgfmathtruncatemacro{\vertexLocalIndex}{\j-2*\indexI}
        \else
          \def\vertexColour{archiveBlue}
          \def\vertexLetter{b}
          \pgfmathtruncatemacro{\vertexLocalIndex}{\j-\indexI}
        \fi\fi
        \fill[\vertexColour] (v\j) circle[radius=3.2pt];
        \node at (label\j) {$\vertexLetter_{\vertexLocalIndex}$};
      }
      \node at (0,-2.36) {$\Gamma_{\indexI}$};
    \end{scope}
  }
\end{tikzpicture}%
}
\caption{Andrásfai graphs $\Gamma_2$, $\Gamma_3$, $\Gamma_4$ and $\Gamma_5$.}
\label{fig:andrasfai}
\end{figure}
\begin{figure}[htbp]
\centering
% Match the four column centres of the scaled Andrasfai drawings.
\scalebox{1}{%
\begin{tikzpicture}[
    x=.60cm,y=.60cm,trim left=-8cm,trim right=8cm,text=figInk,font=\scriptsize,
    edge/.style={draw=black,line width=.53pt,line cap=round,line join=round},
    dot/.style={circle,inner sep=0pt,minimum size=5pt,line width=.45pt},
    vega label/.style={inner sep=.2pt,outer sep=2.6pt}]
  \vegaCompactPanel{0}{0}{\Vega_2}{-6.512}
  \vegaCompactPanel{0}{1}{\Vega_2-r_0}{-2.32}
  \vegaCompactPanel{1}{0}{\Vega_2-y}{2.32}
  \vegaCompactPanel{1}{1}{\Vega_2-\{y,r_0\}}{6.512}
\end{tikzpicture}\par
}
\caption{Vega graphs of index $2$. Colour indicates the edges omitted from
the drawing. Each border vertex is joined to the two six-cycle vertices of its
colour.}
\label{fig:vega}
\end{figure}
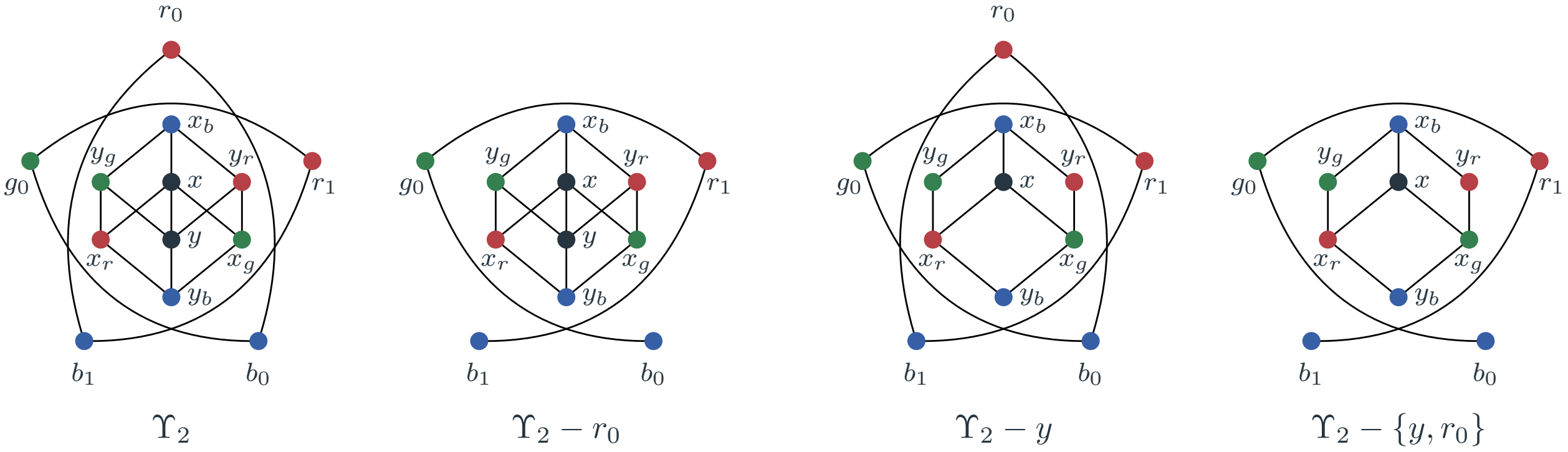

% End of andrasfai
There are four \emph{Vega graph} variants for each index $i\ge2$. To construct
the first one, denoted~$\Vega_i$, start with a copy of the Andrásfai graph
$\Gamma_i$ and, for each colour $j\in\{\red,\blue,\green\}$, add vertices
$x_j,y_j$, joining both of them to every vertex of $J$. Add an edge between
$x_j$ and $y_k$ whenever~$j\ne k$, so that the set $\{x_r,x_b,x_g,y_r,y_b,y_g\}$
induces a six-cycle. Finally add two adjacent vertices $x,y$, join $x$
to~$x_r,x_b,x_g$ and join $y$ to~$y_r,y_b,y_g$. The other Vega graphs of index
$i$ are $\Vega_i-y$, $\Vega_i-r_0$ and~$\Vega_i-\{y,r_0\}$. In the last two
graphs, we omit $r_0$ from $R$ (see Figure~\ref{fig:vega}).

At index $i=2$, there are only three Vega graphs up to isomorphism, on $13$,
$12$ and $11$ vertices. The graphs $\Vega_2-y$ and
$\Vega_2-r_0$ are isomorphic, since the permutation
\begin{equation}\label{eq:aut}
 \varphi=(x\ b_1\ y\ r_0)(x_{\green}\ r_1\ y_{\green}\ b_0)(x_{\red}\ x_{\blue}\ y_{\blue}\ y_{\red})
\end{equation}
is an automorphism of $\Vega_2$ taking $y$ to $r_0$. For a blow-up $H$ of a Vega
graph $\Vega$ and $S\subset V(\Vega)$, write
\begin{equation*}
V_S=\bigcup_{v\in S}V_v.
\end{equation*}
For a deleted vertex $v$, set $V_v=\varnothing$ and for every vertex~$v\in
V(\Vega_i)$ write~$N(V_v)=\bigcup_{w\in N_{\Vega_i}(v)}V_w$. For a nonempty
class this is its common neighbourhood. For~$F\subseteq V(H)$,
write~$e(F)=e(H[F])$. The sets $V_R,V_B,V_G$ are the red, blue and green
\emph{borders} of $H$ and $V_{x_j}$ and $V_{y_j}$ are the \emph{cycle classes} of $j$.

\section{Overview of the proof of Theorem~\ref{thm:main}}
\label{sec:overview}

Let $H$ be an $n$-vertex blow-up of a Vega graph of index $i\geq 2$, with
$\delta(H)>n/3$. We call the amount by which the degree of a vertex exceeds
$n/3$ its \emph{slack} and note that all vertices of a class have the same
slack. Our proof is based on two main constructions for the sparse halves.

Our first construction for the sparse half takes one border in full, say the
blue border $V_B$. Note that the four cycle classes
$V_{x_r},V_{y_r},V_{x_g},V_{y_g}$ have no neighbours in $V_B$ and induce two
disjoint complete bipartite graphs: one between $V_{x_r}$ and $V_{y_g}$, and the
other between $V_{x_g}$ and $V_{y_r}$. We use these four classes to complete the
sparse half. If they do not provide enough vertices, we take them in full and
add the remaining vertices from $V_x\cup V_y$. The border $V_B$ is isolated in
the resulting sparse half, so we only need to count edges among the added
vertices. Proposition~\ref{cor:matching} bounds this number in terms of
$|V_B|$ and the total slack $s(x_r)+s(y_r)+s(x_g)+s(y_g)$ of the four cycle
classes.

Our second construction starts with the larger of the two
sets~$N(V_x)=V_{x_r}\cup V_{x_b}\cup V_{x_g}\cup V_y$ and~$N(V_y)=V_{y_r}\cup
V_{y_b}\cup V_{y_g}\cup V_x$, which are independent and lie outside the border
$V_R\cup V_B\cup V_G$. We describe the case $|N(V_x)|\ge |N(V_y)|$ as the other
case is analogous. If $|N(V_x)|\ge\lfloor n/2\rfloor$, then~$N(V_x)$ contains an
independent set of $\lfloor n/2\rfloor$ vertices. Otherwise, take the set $N(V_x)$ in full, so we need to add~$m=\lfloor n/2\rfloor-|N(V_x)|$ vertices to complete the sparse half. Since
$N(V_x)$ is the larger side, the border has size at least $2m$. Choose any set
$W\subseteq V_R\cup V_B\cup V_G$ of $2m$ vertices and note that $H[W]$ is
homomorphic to $\Gamma_i$, so from~\cite[Theorem~1.2]{BMRS}, there is a
set~$Q\subseteq W$ of $m$ vertices spanning at most $2m^2/25$ edges.
Then, take $F=N(V_x)\cup Q$ to be our sparse half. Since $|F|=\lfloor n/2\rfloor$,
it remains to show that $F$ induces at most $n^2/50$ edges in $H$. Since
$N(V_x)$ is independent, we must count edges within $Q$ and between $Q$ and
$N(V_x)$. The latter are easy to locate: for each colour $j$, the neighbours
in~$N(V_x)$ of a vertex of $Q\cap V_J$ form precisely the cycle class $V_{x_j}$.
The degree condition on the opposite cycle class $V_{y_j}$ bounds $|V_{x_j}|$
from above, limiting the cost of adding each border vertex. When we
have~$|V_R|,|V_B|,|V_G|\le5n/48$, Proposition~\ref{prop:small-border} shows that
these edges, together with those within~$Q$, give a total of at most $n^2/50$
edges, confirming that $F$ is indeed a sparse half.

Together, the two constructions give a sparse half whenever
$|V_x|+|V_y|\le n/18$; for blow-ups of~$\Vega_i$ or~$\Vega_i-y$,
the bound $|V_x|+|V_y|\le n/15$ suffices
(Corollary~\ref{lem:criteria}). These constructions also remain useful
in the remaining cases: degree counts and changes of labelling allow
us to find a large border with sufficiently little slack in its
complementary cycle classes, and apply the first construction.

Consider a Vega graph of index $i\ge3$ and assume $|V_x|+|V_y|>n/18$. Three
suitably chosen neighbourhoods miss $V_x\cup V_y$ and count every other vertex
once, except for one border class counted twice. Since the three degrees sum to
at least $n$, this repeated class has size at least $|V_x|+|V_y|$. Varying
the triple gives $|V_R|,|V_G|\ge(i-1)(|V_x|+|V_y|)$, while $|V_B|\ge|V_G|$. The
upper bound on the total border size gives $|V_x|+|V_y|\le n/15$, while
$|V_R|>n/9$. Thus the red border is large enough and its complementary cycle
classes have small slack for the first construction to apply
(Lemma~\ref{prop:large}).

For $\Vega_2$ and $\Vega_2-y$, we use symmetries of the base graphs to choose a
suitable labelling. In particular, we interchange red and blue so that the total
slack of $V_{x_r},V_{y_r}$ is at least that of $V_{x_b},V_{y_b}$. This favours a
large $V_R$ and leaves less slack in the classes used to complete it. In the
twelve-vertex case, the isomorphism to $\Vega_2-r_0$ provides two further
choices: in the original labels, the new red and blue borders are $V_{x_g}$ and
$V_x\cup V_{y_g}$ (Lemma~\ref{prop:twelve}). For the Gr\"otzsch graph, we use
its Mycielski description, with pentagon vertices $u_j$, shadows $w_j$, and a
vertex $z$ joined to all shadows. After the earlier reductions, if a pentagon
class has size at least $n/10$, we rotate the labelling so that this class is
$V_{u_2}$ and complete it as the red border. Otherwise, choose $V_{w_2}$ to be a
smallest shadow class, take~$V_z\cup V_{u_2}\cup V_{u_0}\cup V_{u_4}$ in full,
and complete from $V_{w_2}$. In both cases, only edges between $V_{u_0},V_{u_4}$
and between $V_z,V_{w_2}$ can contribute (Lemma~\ref{prop:grotzsch}).

\section{Tools for Vega graphs of every index}\label{sec:choose}

Let $H$ be an $n$-vertex blow-up of a Vega graph $\Vega$ of index $i\ge2$. The
border is $V_\Gamma=V_R\cup V_B\cup V_G$. The two independent sides outside the
border are the following sets $N(V_x)=V_{x_{\red}}\cup V_{x_{\blue}}\cup
V_{x_{\green}}\cup V_y$ and~$N(V_y)=V_{y_{\red}}\cup V_{y_{\blue}}\cup
V_{y_{\green}}\cup V_x$. Thus $|V_\Gamma|+|N(V_x)|+|N(V_y)|=n$. For any vertex
$v\in V(\Vega)$, all vertices of $V_v$ have the same neighbourhood in $H$, the
neighbourhood of $V_v$. Finally, for any $u \in V_v$, define the \emph{slack} of
$v$ as ~$s(v)=d_H(u)-n/3$. For each colour $j$, put $s_j=s(x_j)+s(y_j)$.

\subsection{Degree counts}\label{sec:degree-counts}

For each colour $j$, both cycle classes see the whole border $V_J$.
The remaining neighbours of $V_{y_j}$ form $N(V_x)\setminus V_{x_j}$,
and those of $V_{x_j}$ form $N(V_y)\setminus V_{y_j}$. Thus
\begin{equation}\label{eq:cycle-degrees}
 d_H(u)=
 \begin{cases}
 |V_J|+(|N(V_x)|-|V_{x_j}|) & \text{if }u\in V_{y_j},\\
 |V_J|+(|N(V_y)|-|V_{y_j}|) & \text{if }u\in V_{x_j}.
 \end{cases}
\end{equation}
We first relate the degree slacks to the size of~$V_x\cup V_y$ and to the number
of border vertices missed by a class~$V_v$. These identities will help us
control the slack in the cycle classes used to complete a border. Part (i) of
the following fact is in~\cite[proof of Fact~4.5]{LPR} and we prove it here for
completeness.

\begin{fact}\label{lem:cycle-counts}
Let $H$ be an $n$-vertex blow-up of a Vega graph. Then,
\begin{enumerate}
\item\label{item:degree-sum}
$|V_x|+|V_y|=s_\red+s_\blue+s_\green$;
\item\label{item:missed-border} For $j\in\{r,b,g\}$ and $v\in J$, $V_v$ misses $|V_J|-s(v)-s(x_j)-s(y_j)$ vertices of $V_\Gamma\setminus V_J$.
\end{enumerate}
\end{fact}
\begin{proof}
For item~\textup{(\ref{item:degree-sum})} choose one vertex from each of the six
cycle classes $V_{x_r},V_{y_r},V_{x_b},V_{y_b},V_{x_g},V_{y_g}$ and sum their
degrees. Each vertex of a border $V_J$ is adjacent to the chosen vertices in
$V_{x_j}$ and $V_{y_j}$. Vertices of $V_{x_j}$ are adjacent to the chosen
vertices in $V_{y_k}$ for the two colours $k\ne j$, and similarly with~$x$ and
$y$ interchanged. Thus every vertex outside $V_x\cup V_y$ is counted twice.
Since vertices of $V_x$ are adjacent to the three chosen vertices in
$V_{x_r},V_{x_b},V_{x_g}$, and vertices of $V_y$ to those in
$V_{y_r},V_{y_b},V_{y_g}$, we obtain $2n+s_\red+s_\blue+s_\green
=2(n-|V_x|-|V_y|)+3(|V_x|+|V_y|) =2n+|V_x|+|V_y|$, which proves
\textup{(\ref{item:degree-sum})}.
\vspace{0.2cm}

For~\textup{(\ref{item:missed-border})}, given $v\in J$, let $M$ be the set of
border vertices outside $V_J$ with no neighbour in $V_v$. We sum the sizes of
the neighbourhoods of $V_v,V_{x_j},V_{y_j}$. Each vertex of $V_J$ is counted
twice, through the sets $V_{x_j}$ and $V_{y_j}$, whereas the vertices of $M$ are
missed and every other vertex is counted once. Then we
have~$n+s(v)+s(x_j)+s(y_j)=n+|V_J|-|M|$, which gives
$|M|=|V_J|-s(v)-s(x_j)-s(y_j)$.
\end{proof}

We next bound the total border size and compare the blue border and
cycle classes with their green counterparts. The same comparisons hold
for red when~$r_0$ is present, and the resulting ordering will improve
the edge bound when completing a border.

\begin{proposition}\label{prop:class-bounds}
Let $H$ be an $n$-vertex blow-up of a Vega graph $\Vega$
with $\delta(H)>n/3$. Then,
\begin{enumerate}
\item\label{item:border-bound}
$|V_\Gamma|\le n/3+|V_x|+|V_y|$, and $|V_\Gamma|\le n/3$ if
$y\in V(\Vega)$.
\item\label{item:colour-order}
$|V_B|\ge |V_G|+s_b$, $|V_{x_b}|\ge |V_{x_g}|$ and $|V_{y_b}|\ge |V_{y_g}|$. Furthermore, if $r_0\in V(\Vega)$, then\\ 
 $|V_R|\ge |V_G|+s_r$, $|V_{x_r}|\ge |V_{x_g}|$ and $|V_{y_r}|\ge |V_{y_g}|$.
\end{enumerate}
\end{proposition}

\begin{proof}
For item~\textup{(\ref{item:border-bound})}, first note that $|N(V_x)|\ge n/3$.
Now choose one vertex from each of~$V_{x_r},V_{x_b},V_{x_g}$ and sum their
degrees. Each border vertex is counted once, through the chosen vertex of its
colour. Each vertex of~$V_{y_r}\cup V_{y_b}\cup V_{y_g}$ is counted twice,
through the chosen vertices of the other two colours. Each vertex of~$V_x$ is
counted three times, and no other vertices are counted. Since the chosen
vertices have degree at least~$n/3$, we obtain
 \begin{equation*}
 n \le |V_\Gamma| +2\bigl(|V_{y_r}|+|V_{y_b}|+|V_{y_g}|\bigr)+3|V_x|=|V_\Gamma|+2|N(V_y)|+|V_x|.
 \end{equation*}
The last equality follows from the fact that~$N(V_y)$ is the disjoint union
of~$V_{y_r},V_{y_b},V_{y_g}$ and~$V_x$.
Substituting~$|N(V_y)|=n-|V_\Gamma|-|N(V_x)|$ and rearranging gives
\[
 |V_\Gamma|\le n-2|N(V_x)|+|V_x|
 \le n/3+|V_x|
 \le n/3+|V_x|+|V_y|,
\]
which proves the first part of item~\textup{(\ref{item:border-bound})}.
Furthermore, if~$y\in V(\Vega)$, the neighbourhood of~$V_y$ is~$N(V_y)$, so
also~$|N(V_y)|\ge n/3$. In this case, $|V_\Gamma|=n-|N(V_x)|-|N(V_y)|\le n/3$.
\vspace{0.2cm}

To prove item~\textup{(\ref{item:colour-order})} note that the border neighbours
of~$V_{b_{i-1}}$ form the set~$V_R$. Thus, among the border vertices
outside~$V_B$, the ones missed by~$V_{b_{i-1}}$ are those in~$V_G$. Then,
Fact~\ref{lem:cycle-counts}\textup{(\ref{item:missed-border})} gives
\[
 |V_B|-|V_G|=s(b_{i-1})+s_b\ge s_b.
\]
To compare~$V_{x_b}$ and~$V_{x_g}$, consider the neighbourhoods
of~$V_{y_b}$ and~$V_{y_g}$. These are, respectively,
\[
 V_B\cup(N(V_x)\setminus V_{x_b})
 \qquad\text{and}\qquad
 V_G\cup(N(V_x)\setminus V_{x_g}).
\]
 Subtracting their sizes cancels the common term~$|N(V_x)|$. Using the degree
estimates in~\eqref{eq:cycle-degrees} and~$s_b=s(x_b)+s(y_b)$, we obtain
\begin{equation*}
 |V_{x_b}|-|V_{x_g}|
 =|V_B|-|V_G|-s(y_b)+s(y_g)
 =s(b_{i-1})+s(x_b)+s(y_g)\ge0.
\end{equation*}
Similarly, comparing the neighbourhoods of~$V_{x_b}$
and~$V_{x_g}$ cancels the common term~$|N(V_y)|$ and gives
\[
 |V_{y_b}|-|V_{y_g}|
 =s(b_{i-1})+s(y_b)+s(x_g)\ge0.
\]
Both inequalities follow from the nonnegativity of the slacks.

For the second part of item~\textup{(\ref{item:colour-order})}, suppose~$r_0\in
V(\Vega)$ and note that the border neighbours of~$V_{r_0}$ form~$V_B$, so the
vertices outside~$V_R$ missed within the border are again exactly those
in~$V_G$. The same argument, with red in place of blue and~$r_0$ in place
of~$b_{i-1}$, proves the red comparisons, which concludes the proof.
\end{proof}

The upper bound on the border size is complemented by a lower bound:
large centre classes force large borders. Three suitable neighbourhoods
miss~$V_x\cup V_y$ and count one border class twice; this observation
will provide a large border to complete when~$i\ge3$.
The three-neighbourhood count used below appears
in~\cite[proof of Fact~4.5]{LPR}.
Here we apply the minimum-degree condition to obtain lower bounds.

\begin{proposition}\label{lem:three-border}
Let $H$ be an $n$-vertex blow-up of a Vega graph of index $i$
with $\delta(H)>n/3$. Then 
$$
|V_R|,|V_B|,|V_G| \geq
(i-1)(|V_x|+|V_y|).
$$
\end{proposition}
\begin{proof}
Fix $k$ with $0\le k\le i-2$. In $\Gamma_i$, the neighbourhoods of $b_{k+1}$ and
$g_k$ meet $R$ in $\{r_0,\ldots,r_{k+1}\}$ and $\{r_{k+1},\ldots,r_{i-1}\}$,
respectively. These sets cover $R$ and overlap only at $r_{k+1}$. Among
$r_{k+1}, b_{k+1}, g_k$, a blue vertex $b_j$ is adjacent
only to $g_k$ when $j\le k$, and only to $r_{k+1}$ when $j>k$. Similarly, a
green vertex $g_j$ is adjacent only to $r_{k+1}$ when $j\le k$, and only to
$b_{k+1}$ when $j>k$. Thus every border vertex is counted once, except
$r_{k+1}$, which is counted twice. Replacing $b_{k+1}$ by $b_k$ removes
$r_{k+1}$ from its neighbourhood and adds $g_k$, which is then counted twice.
These counts remain valid when~$r_0$ is removed. In each triple, the red vertex
sees $x_r,y_r$, the blue vertex sees $x_b,y_b$, and the green vertex sees
$x_g,y_g$. These are their only neighbours on the six-cycle, and none of the
three vertices is adjacent to either centre. Thus, in the blow-up, we have
\[
\begin{alignedat}{2}
 |N(V_{r_{k+1}})| &{}+|N(V_{b_{k+1}})| &{}+|N(V_{g_k})|
 &=n-|V_x|-|V_y|+|V_{r_{k+1}}|,\\
 |N(V_{r_{k+1}})| &{}+|N(V_{b_k})| &{}+|N(V_{g_k})|
 &=n-|V_x|-|V_y|+|V_{g_k}|.
\end{alignedat}
\]
Each summand is the degree of a vertex of $H$, so each sum is at least $n$. Hence
$|V_{r_{k+1}}|\ge |V_x|+|V_y|$ and $|V_{g_k}|\ge |V_x|+|V_y|$.
Summing over $k$ gives the red and green bounds, since $|V_{r_0}|\ge0$.
The blue bound follows from $|V_B|\ge |V_G|$ in~Proposition~\ref{prop:class-bounds}\textup{(\ref{item:colour-order})}.
\end{proof}

\subsection{Completing one border}
Throughout this subsection, assume $\delta(H)>n/3$.
Given a colour~$t$, let $j,k$ be the other two colours. We keep the whole
border $V_T$ and look for the remaining vertices among the cycle classes of
colours $j,k$ and the centres. None of these classes has a neighbour in $V_T$.

The four cycle classes induce two disjoint complete
bipartite graphs. The neighbourhoods of $V_{y_j}$ and $V_{x_k}$ are disjoint
and together miss exactly $V_T$, $V_{x_j}$ and $V_{y_k}$.
Subtracting the two neighbourhood sizes and $|V_T|$ from $n$ gives the first
identity below. Interchanging $j$ and $k$ gives the second.
\begin{equation}\label{eq:pair-orders}
 \begin{aligned}
 |V_{x_j}|+|V_{y_k}|&=n/3-|V_T|-s(y_j)-s(x_k),\\
 |V_{x_k}|+|V_{y_j}|&=n/3-|V_T|-s(y_k)-s(x_j).
 \end{aligned}
\end{equation}
Their total order is therefore
\begin{equation}\label{eq:edge-sums}
 c=|V_{x_j}|+|V_{y_k}|+|V_{x_k}|+|V_{y_j}|=2n/3-2|V_T|-s(x_j)-s(y_j)-s_k.
\end{equation}

To see that enough vertices are available, choose an edge between $V_J$
and $V_K$. Such an edge exists for every pair of colours in every Vega graph of index $i$. Indeed, the green vertex $g_0$ sees both the red vertex
$r_{i-1}$ and the blue vertex $b_0$, and $r_{i-1}b_{i-1}$ joins red to blue.
The neighbourhoods of the endpoints of the chosen edge are disjoint and
lie in the border and the four cycle classes. Thus~$|V_\Gamma|+c\ge2n/3$.
Substituting~\eqref{eq:edge-sums} and using Proposition~\ref{prop:class-bounds}\textup{(\ref{item:border-bound})}
gives
\begin{equation}\label{eq:border-edge}
 2|V_T|+s(x_j)+s(y_j)+s_k\le |V_\Gamma|\le n/3+|V_x|+|V_y|.
\end{equation}
Since $|V_x|+|V_y|=s_t+s(x_j)+s(y_j)+s_k$, this gives
$|V_T|\le n/6+s_t/2$. Consequently the available classes have total order
$|V_T|+c+|V_x|+|V_y|=2n/3-|V_T|+s_t\ge n/2$.

The preceding count guarantees enough vertices to complete~$V_T$.
The next proposition makes this half sparse when~$V_T$ is large and
the four complementary cycle classes have little total slack.
An ordering of their sizes allows a smaller border and more slack.

\begin{proposition}\label{cor:matching}
Let $H$ be an $n$-vertex blow-up of a Vega graph with $\delta(H)>n/3$. 
Then $V_T$ can be extended to a sparse half under
either of the following conditions, where $\{t,j,k\}=\{r,b,g\}$:
\begin{enumerate}
\item\label{case:ordered} $s(x_j)+s(y_j)+s_k\le n/15$ and $|V_T|\ge n/10$,
with $|V_{x_j}|\ge |V_{x_k}|$ and $|V_{y_j}|\ge |V_{y_k}|$.
\item\label{case:big} $s(x_j)+s(y_j)+s_k\le n/18$ and $|V_T|\ge 5n/48$.
\end{enumerate}
\end{proposition}
\begin{proof}
We need $m=\lfloor n/2\rfloor-|V_T|$ more vertices, where $|V_T|\le n/3$
by~\eqref{eq:pair-orders}. The border has no neighbours among the four
cycle classes or the centres, so we need only count edges among the vertices
we add. Figure~\ref{fig:half-colour} shows the two possibilities.
\vegaHalfColourFigure

Both cases use bounds on the sum of the edge counts of two complete bipartite
graphs of orders~$h_1,h_2$, each with an $x$-side and a $y$-side. The graphs
need not be disjoint. If the larger $x$-side is paired with the smaller
$y$-side, reversing this pairing of side sizes can only increase the sum of
their products. The increase is the product of the differences between the two
$x$-side sizes and between the two $y$-side sizes. The sums for the two pairings
add to the product of the sums of the $x$-side sizes and the $y$-side sizes,
which is at most $(h_1+h_2)^2/4$. Thus the original sum of edge counts is at
most $(h_1+h_2)^2/8$. Without any condition on the side sizes, bounding the two edge
counts separately gives the upper bound
\begin{equation}\label{eq:completion-cost}
 \frac{h_1^2+h_2^2}{4}
 =\frac{(h_1+h_2)^2+(h_1-h_2)^2}{8}.
\end{equation}

\emph{If $m\le c$,} the four cycle classes suffice. Their two components
have total order $c$, and their orders differ by at most
$s(x_j)+s(y_j)+s_k$ by~\eqref{eq:pair-orders}. Choose $m$ of the $c$
vertices uniformly. Each edge survives with probability
$m(m-1)/(c(c-1))\le(m/c)^2$. In the ordered case the larger $x$-side
meets the smaller $y$-side, so some half $F$ satisfies $8e(F)\le m^2$.
Since $m\le n/2-|V_T|$, the assumption~$|V_T|\ge n/10$ gives $m\le2n/5$.
In general,~\eqref{eq:completion-cost} gives
$8e(F)\le m^2+(s(x_j)+s(y_j)+s_k)^2$ for some half $F$.

\emph{If $m>c$,} take all four cycle classes and $m-c$ vertices from $V_x \cup
V_y$, together with $V_T$, to form a half $F$. This is possible since
$|V_T|+c+|V_x|+|V_y|\ge n/2$. The edges of $H[F]$ are covered by two complete
bipartite subgraphs. Each is obtained from one of the original components by
adjoining the chosen vertices of $V_x$ to its $y$-side and those of $V_y$ to its
$x$-side. Only edges between the two centre classes occur in both subgraphs.
Both subgraphs gained the same vertices, so the comparisons between
corresponding sides and the difference of their orders are unchanged. Their
orders sum to~$c+2(m-c)=2m-c$, counting their common vertices twice. The same
two edge bounds therefore hold with $2m-c$ in place of $m$.

It remains to bound the total order used in each case. By the definition
of $m$ and~\eqref{eq:edge-sums},
\[
 m\le n/2-|V_T|,\qquad 2m-c\le n/3+s(x_j)+s(y_j)+s_k.
\]
In \textup{(\ref{case:ordered})}, the hypothesis $|V_T|\ge n/10$ gives
$m\le2n/5$, while $s(x_j)+s(y_j)+s_k\le n/15$ gives the inequality $2m-c\le2n/5$.
Thus $8e(F)\le(2n/5)^2$ in both cases, proving
\textup{(\ref{case:ordered})}.

In \textup{(\ref{case:big})}, the edge bounds above give
\[
 8e(F)\le
 \begin{cases}
 (n/2-5n/48)^2+(n/18)^2 & \text{if }m\le c,\\
 (n/3+n/18)^2+(n/18)^2 & \text{if }m>c.
 \end{cases}
\]
The first line uses $|V_T|\ge5n/48$ to bound $m$, and both lines use
$s(x_j)+s(y_j)+s_k\le n/18$. Each right-hand side is less than
$(2n/5)^2$, so $e(F)<n^2/50$, proving
\textup{(\ref{case:big})}. \qedhere
\end{proof}

By~Proposition~\ref{prop:class-bounds}\textup{(\ref{item:colour-order})}, the ordering in \completioncase{case:ordered}
holds for a red border in every Vega graph, and for a blue border
in $\Vega_i$ and $\Vega_i-y$.

\subsection{Starting with one side outside the border}
The next construction completes the larger of the independent sets $N(V_x),N(V_y)$
with vertices from the border.

For this construction, we must control both the edges within the added
border vertices and those joining them to the chosen independent side.
The sparse-half result for Andr\'asfai graphs handles the first count;
small borders and the degree condition handle the second.

\newpage
\begin{proposition}\label{prop:small-border}
Let $H$ be an $n$-vertex blow-up of a Vega graph. Suppose every
vertex in a cycle class has degree greater than $n/3$.
If $|V_J|\le5n/48$ for every colour $j$, then $H$ contains a sparse half.
\end{proposition}
\begin{proof}
We prove the case $|N(V_x)|\ge |N(V_y)|$ as when $|N(V_y)|>|N(V_x)|$, the same
argument uses~$N(V_y)$ and the degree bounds on the $x$-classes in place of
$N(V_x)$ and the $y$-classes. If we have~$|N(V_x)|\ge\lfloor n/2\rfloor$, then
$N(V_x)$ contains an independent set of $\lfloor n/2\rfloor$ vertices and hence a sparse half. Otherwise we
put~$m=\lfloor n/2\rfloor-|N(V_x)|$. Since $2|N(V_x)|\ge
|N(V_x)|+|N(V_y)|=n-|V_\Gamma|$, we obtain that~$2m\le n-2|N(V_x)|\le |V_\Gamma|$.
Choose a set $W$ of $2m$ border vertices. Sending each vertex to the
corresponding vertex of $\Gamma_i$ gives a homomorphism from $H[W]$ to
$\Gamma_i$; some classes may be missed. By~\cite[Theorem~1.2]{BMRS}, there is an
$m$-vertex set $Q\subseteq W$ with $e(Q)\le(2m)^2/50=2m^2/25$. Only $Q$ is added
to $N(V_x)$: take $F=N(V_x)\cup Q$ (Figure~\ref{fig:half-outer}).

\begin{figure}[!htbp]
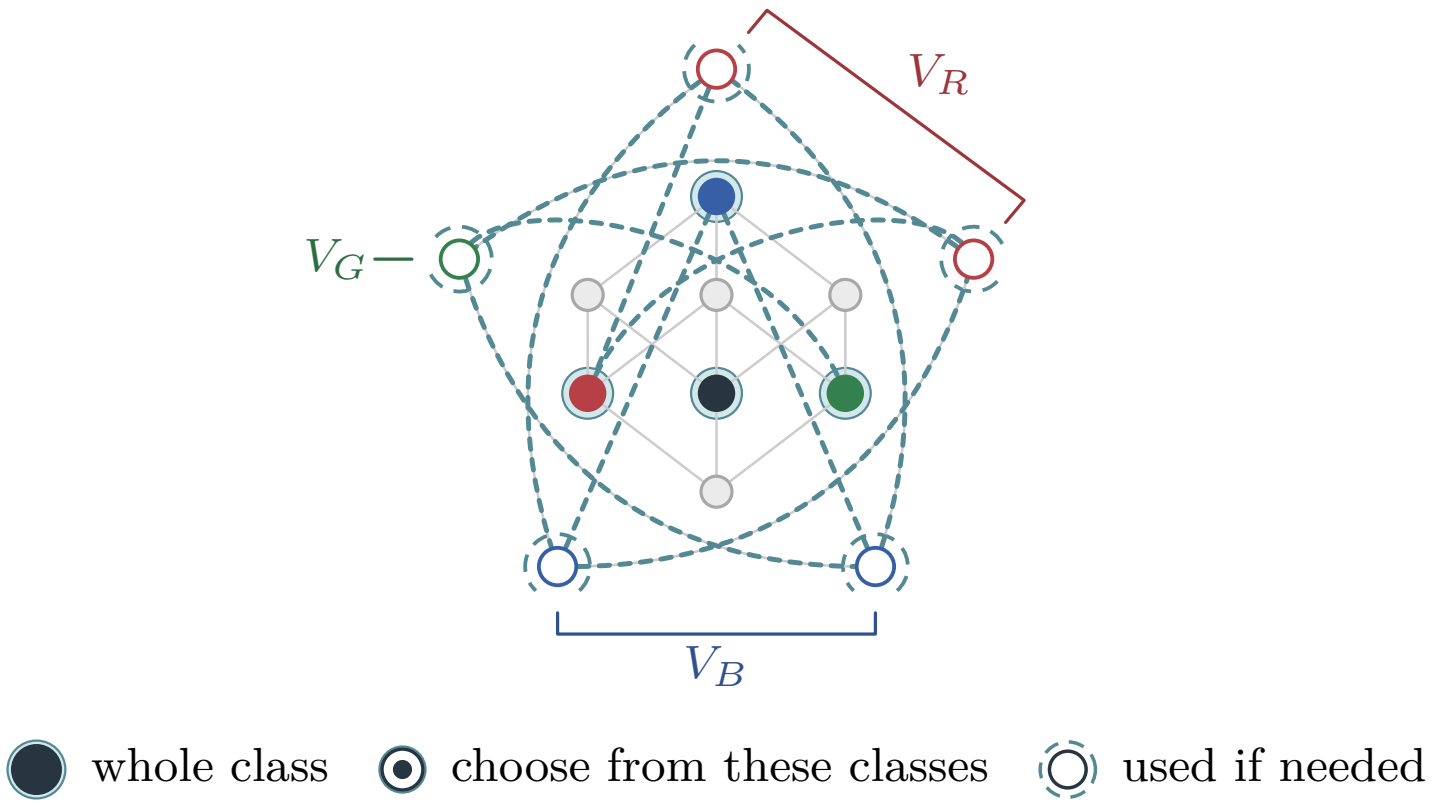

  \centering
  \scalebox{1.10}{%
    \vegaHalfPanel{0}{0}{1}{xr,xb,xg,y}{}{p0,p1,p2,p3,p4}%
      {\vegaBaseBorderEdges{optional edge}{0}%
       \draw[optional edge] (p0)--(xr)
         (p1).. controls (2.2,1.7) and (-.6,1.3) ..(xr)
         (p2)--(xb) (p3)--(xb)
         (p4).. controls (-2.2,1.7) and (.6,1.3) ..(xg);}{}%
  }%
  \vegaHalfLegend
  \caption{Taking $N(V_x)$ together with $m$ vertices from the three indicated borders.
    The dashed edges show which pairs of classes may contribute edges.}
  \label{fig:half-outer}
\end{figure}

Each vertex of $V_J$ has exactly $|V_{x_j}|$ neighbours in $N(V_x)$.
Since each vertex of $V_{y_j}$ has degree greater than $n/3$,
equation~\eqref{eq:cycle-degrees} and $|N(V_x)|\le n/2-m$ give
\[
 |V_{x_j}|\le |V_J|+|N(V_x)|-n/3\le 5n/48+n/6-m=13n/48-m.
\]
This holds for every border vertex, so it applies to the sparse set $Q$ chosen
above. Thus at most a total of $m(13n/48-m)$ edges join $Q$ to $N(V_x)$. Adding
all the edges in $Q$ and completing the square gives
\[
 e(F)\le m(13n/48-m)+\frac{2m^2}{25}
 <\frac{n^2}{50}. \qedhere
\]
\end{proof}

\begin{corollary}\label{lem:criteria}
Let $H$ be an $n$-vertex blow-up of a Vega graph $\Vega$ of index $i$  with $\delta(H)>n/3$.
Then~$H$ contains a sparse half if either of the following holds:
\begin{enumerate}
\item\label{case:centres-fifteen}
$\Vega$ is $\Vega_i$ or $\Vega_i-y$, and $|V_x|+|V_y|\le n/15$.

\item\label{case:centres-eighteen}
$\Vega$ is $\Vega_i-r_0$ or $\Vega_i-\{y,r_0\}$,
and $|V_x|+|V_y|\le n/18$.
\end{enumerate}
\end{corollary}
\begin{proof}
If every border has order at most $5n/48$, apply
Proposition~\ref{prop:small-border}. Otherwise choose a largest border
$V_T$. We may take $t\in\{\red,\blue\}$, since blue is at least as
large as green by~Proposition~\ref{prop:class-bounds}\textup{(\ref{item:colour-order})}. The other two colours have
total slack $|V_x|+|V_y|-s_t\le |V_x|+|V_y|$ by~Fact~\ref{lem:cycle-counts}\textup{(\ref{item:degree-sum})}.
In \textup{(\ref{case:centres-fifteen})}, the other two colours satisfy
the ordering in~Proposition~\ref{prop:class-bounds}\textup{(\ref{item:colour-order})} for either choice of $t$.
Since $|V_T|>5n/48>n/10$ and $|V_x|+|V_y|\le n/15$,
\completioncase{case:ordered} applies.
In \textup{(\ref{case:centres-eighteen})}, their total slack is at most
$n/18$, so \completioncase{case:big} applies.
\end{proof}

\newpage 
\section{Sparse halves in blow-ups of Vega graphs}\label{sec:large}

Throughout this section, let $H$ be an $n$-vertex blow-up of a Vega graph with $\delta(H)>n/3$.
We treat all Vega graphs of index $i\ge3$ together. At index two,
we first use the pentagonal border of~$\Vega_2$ and $\Vega_2-y$.
For the eleven-vertex graph we use the rotations of a different pentagon.

\subsection{Vega graphs of index at least three}\label{sec:large-vegagraphs}
 
For $i\ge3$, each border has at least $2(|V_x|+|V_y|)$ vertices. If
Corollary~\ref{lem:criteria} does not already apply, the red border therefore
has more than $n/9$ vertices. The upper bound on the total border size
then gives $|V_x|+|V_y|\le n/15$, which bounds the blue and green slack
and allows us to complete the red border. 

\begin{lemma}\label{prop:large}
Let $H$ be an $n$-vertex blow-up of a Vega graph of index $i\ge3$.
If $\delta(H)>n/3$, then $H$ contains a sparse half.
\end{lemma}
\begin{proof}
By Corollary~\ref{lem:criteria}, we may assume $|V_x|+|V_y|>n/18$.
By Proposition~\ref{lem:three-border}, each border has order at least
$(i-1)(|V_x|+|V_y|)\ge2(|V_x|+|V_y|)$. Summing over the three borders
and applying Proposition~\ref{prop:class-bounds}\textup{(\ref{item:border-bound})} gives
\[
 6(|V_x|+|V_y|)\le |V_\Gamma|\le n/3+|V_x|+|V_y|,
\]
so $|V_x|+|V_y|\le n/15$. Note that the red border satisfies
$|V_R|\ge2(|V_x|+|V_y|)>n/9>n/10$, and~$s_\blue+s_\green\le |V_x|+|V_y|\le n/15$
by~Fact~\ref{lem:cycle-counts}\textup{(\ref{item:degree-sum})}.
Proposition~\ref{prop:class-bounds}\textup{(\ref{item:colour-order})} gives
$|V_{x_b}|\ge |V_{x_g}|$ and $|V_{y_b}|\ge |V_{y_g}|$. Thus,
\completioncase{case:ordered} extends $V_R$ to a sparse half.
\end{proof}

\subsection{The full pentagonal border}\label{sec:intact}

By reflecting the pentagon, we may choose the labelling so that $s_\red\ge s_\blue$.
The red slack then contributes to the lower bound $|V_R|\ge |V_{g_0}|+s_\red$,
while the four cycle classes used to complete $V_R$ have total slack $s_\blue+s_\green$.
For $\Vega_2-y$, the isomorphism with $\Vega_2-r_0$ gives two further choices of border.

\begin{lemma}\label{prop:twelve}
Let $H$ be an $n$-vertex blow-up of $\Vega_2$ or $\Vega_2-y$.
If $\delta(H)>n/3$, then $H$ contains a sparse half.
\end{lemma}
\begin{proof}
To apply \completioncase{case:ordered}, we seek a red or blue border of
order at least $n/10$ whose four complementary cycle classes have total
slack at most $n/15$. In each labelling, put $q=|V_{r_0}|+|V_{b_1}|$.
We first show that it is
enough to find a labelling in which
\begin{equation}\label{eq:index-two-choice}
 |V_x|+|V_y|+|V_{g_0}|+q\ge\frac n5,
 \qquad
 |V_x|+|V_y|+|V_{g_0}|-q\le\frac{2n}{15}.
\end{equation}
The sum will ensure a large border, and the difference will bound the
slack of the classes used to complete it.

Here $G=\{g_0\}$, and $V_{r_0},V_{b_1}$ are precisely the classes in the other
two borders missed by $V_{g_0}$.
Fact~\ref{lem:cycle-counts}\textup{(\ref{item:missed-border})} therefore gives
$s_\green\le |V_{g_0}|-q$. To verify the criterion, we may assume $s_\red\ge
s_\blue$. Indeed, the reflection exchanging $r_0$ with $b_1$, $r_1$ with $b_0$,
and the red and blue cycle vertices preserves~$|V_x|+|V_y|$, and
also~$|V_{g_0}|$ and $q$. We will complete red, whose two cycle classes account
for at least half of the red and blue slack. Since $2s_\red\ge
|V_x|+|V_y|-s_\green$
by~Fact~\ref{lem:cycle-counts}\textup{(\ref{item:degree-sum})} and $|V_R|\ge
|V_{g_0}|+s_\red$
by~Proposition~\ref{prop:class-bounds}\textup{(\ref{item:colour-order})}, we have
 \begin{equation*}
  2|V_R| \ge 2|V_{g_0}|+|V_x|+|V_y|-s_\green \ge |V_x|+|V_y|+|V_{g_0}|+q.
 \end{equation*}
 Similarly, using $s_r\ge s_b$,
 \begin{equation*} 
  2(s_\blue+s_\green) \le |V_x|+|V_y|+s_\green \le |V_x|+|V_y|+|V_{g_0}|-q.
 \end{equation*}
Thus~\eqref{eq:index-two-choice} gives both required bounds.
Blue and green are ordered by~Proposition~\ref{prop:class-bounds}\textup{(\ref{item:colour-order})}, so
\completioncase{case:ordered} completes red.

\smallskip\noindent\emph{Thirteen vertices.}
In $\Vega_2$ the automorphism~\eqref{eq:aut} exchanges $\{x,y\}$ with
$\{r_0,b_1\}$. Choose a labelling with $|V_x|+|V_y|\le q$.
By Corollary~\ref{lem:criteria}, we may assume $|V_x|+|V_y|>n/15$.
The green slack bound gives $q\le |V_{g_0}|$.
The green border is a smallest border by~Proposition~\ref{prop:class-bounds}\textup{(\ref{item:colour-order})}, and
$|V_\Gamma|\le n/3$ by Proposition~\ref{prop:class-bounds}\textup{(\ref{item:border-bound})}. Hence
\[
 \frac n{15}<|V_x|+|V_y|\le q\le |V_{g_0}|\le\frac n9, 
\]
which gives $|V_x|+|V_y|+q+|V_{g_0}| \geq n/5$, while 
\begin{equation*}
|V_x|+|V_y|+|V_{g_0}|-q\le |V_{g_0}|\le n/9<2n/15,
\end{equation*}
which proves~\eqref{eq:index-two-choice}.

\smallskip\noindent\emph{Twelve vertices.}
In $\Vega_2-y$ we have $|V_x|+|V_y|=|V_x|$. The automorphism
\[
 (x\ y_\green)(x_\green\ g_0)(y_\red\ b_0)(y_\blue\ r_1)
\]
exchanges $|V_x|+|V_{g_0}|$ and $|V_{y_\green}|+|V_{x_\green}|$, and fixes
$r_0,b_1$. By Corollary~\ref{lem:criteria} applied in both labellings,
we may assume $|V_x|,|V_{y_\green}|>n/15$. Choose the labelling with
$|V_x|+|V_{g_0}|\le |V_{y_\green}|+|V_{x_\green}|$.

The isomorphism $\varphi$ in~\eqref{eq:aut} gives a second presentation of
$H$, with base graph $\Vega_2-r_0$. Keep the class-size subscripts from
$\Vega_2-y$. In the second presentation, the blue border consists of
$V_x,V_{y_\green}$ and has order $|V_x|+|V_{y_\green}|>2n/15$.
The red and green borders are $V_{x_\green}$ and $V_{g_0}$,
respectively, and the centres are $V_{r_0},V_{b_1}$.
Thus the total six-cycle slack is $q$ by~Fact~\ref{lem:cycle-counts}\textup{(\ref{item:degree-sum})}.
Our choice of labelling and the border bound for $\Vega_2-r_0$ give
\[
 2(|V_x|+|V_{g_0}|)\le |V_x|+|V_{y_\green}|+|V_{x_\green}|+|V_{g_0}|\le n/3.
\]

First try to complete the blue border $V_x\cup V_{y_\green}$ in this second
presentation. Let us consider the slack $S=s(y_r)+s(y_b)+s(b_0)+s(r_1)$ of the
four cycle classes used to complete it. Since we
have~$|V_x|+|V_{y_\green}|>5n/48$, \completioncase{case:big} gives a sparse half
if $S\le n/18$. We may therefore assume $S>n/18$. Since $q$ is the total slack
of all six cycle classes, $S\le q$. Applying~\eqref{eq:border-edge} to $V_x\cup
V_{y_\green}$ also gives $S\le |V_{x_\green}|+|V_{g_0}|-|V_x|-|V_{y_\green}|$.
Consequently
\begin{equation}\label{eq:twelve-alternative}
 q>n/18,
 \qquad |V_{x_\green}|+|V_{g_0}|>|V_x|+|V_{y_\green}|+n/18.
\end{equation}

Back in $\Vega_2-y$, the second inequality in~\eqref{eq:index-two-choice}
holds, since
\[
 |V_x|+|V_{g_0}|-q<n/6-n/18=n/9<2n/15.
\]
If the first also holds, we are done. Otherwise
\[
 |V_{g_0}|+q<n/5-|V_x|<2n/15<|V_x|+|V_{y_\green}|.
\]
Since $|V_{g_0}|\ge q$, this gives $q<n/15$ and $|V_x|+|V_{y_\green}|-|V_{g_0}|>q$.
In the second presentation,~\eqref{eq:twelve-alternative} now gives
\[
 |V_{x_\green}|>|V_x|+|V_{y_\green}|-|V_{g_0}|+n/18>q+n/18>n/9.
\]
Its red border therefore has order greater than $n/10$, and the slack
of the four complementary cycle classes is at most $q<n/15$.
In this presentation Proposition~\ref{prop:class-bounds}\textup{(\ref{item:colour-order})} gives
$|V_{x_r}|\ge |V_{b_0}|$ and~$|V_{x_b}|\ge |V_{r_1}|$,
so \completioncase{case:ordered} extends $V_{x_\green}$ to a sparse half.
\end{proof}

\subsection{The eleven-vertex Vega graph -- The Gr\"otzsch graph}
\label{sec:grotzsch}

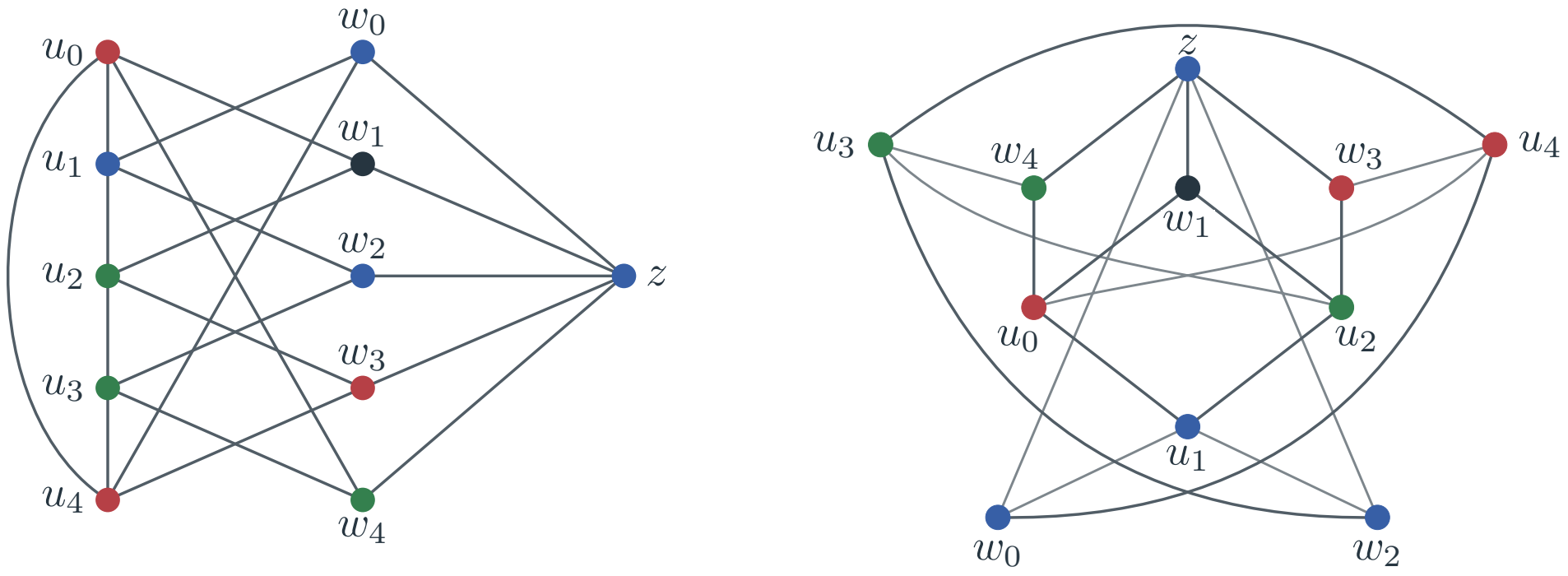
\begin{figure}[htbp]
  \centering
  \begin{tabular}{@{}c@{\hspace{1.15cm}}c@{}}
    \raisebox{-.5\height}{%
      \begin{tikzpicture}[x=1cm,y=.90cm,font=\small,text=figInk,
          edge/.style={draw=figInk!80,line width=.65pt,line cap=round,line join=round},
          vertex label/.style={inner sep=0pt,outer sep=0pt}]
          \grotzschColumnEdges
          \foreach \v/\col in {u0/archiveRed,u1/archiveBlue,u2/archiveGreen,
            u3/archiveGreen,u4/archiveRed,w0/archiveBlue,w1/figInk,
            w2/archiveBlue,w3/archiveRed,w4/archiveGreen,z/archiveBlue}{
            \fill[\col] (\v) circle[radius=2.8pt];
          }
          \foreach \j in {0,...,4}
            \node[vertex label,anchor=east] at ([xshift=-5pt]u\j) {$u_{\j}$};
          \foreach \j in {0,...,3}
            \node[vertex label,anchor=south] at ([yshift=4pt]w\j) {$w_{\j}$};
          \node[vertex label,anchor=north] at ([yshift=-4pt]w4) {$w_4$};
          \node[vertex label,anchor=west] at ([xshift=5pt]z) {$z$};
        \end{tikzpicture}%
    } &
    \raisebox{-.5\height}{%
      \begin{tikzpicture}[x=.99cm,y=.94cm,font=\small,text=figInk,
        edge/.style={draw=figInk!80,line width=.65pt,line cap=round,line join=round},
        cross edge/.style={draw=figInk!60,line width=.55pt,line cap=round},
        dot/.style={circle,minimum size=5.6pt,inner sep=0pt,outer sep=0pt,line width=0pt},
        vertex label/.style={inner sep=.35pt,outer sep=0pt,fill=white}]
        \vegaBaseCoordinates
        % The eight incidences between the border and the six-cycle.
        \draw[cross edge] (p1)--(yr) (p4)--(yg) (p2)--(yb) (p3)--(yb);
        \draw[cross edge]
          (p1) .. controls (1.58,-.17) and (-.25,-.20) .. (xr)
          (p4) .. controls (-1.58,-.17) and (.25,-.20) .. (xg)
          (p2)--(xb) (p3)--(xb);
        \vegaBaseBorderEdges{edge}{1}
        \vegaBaseOuterEdges{edge}{1}
        \vegaBaseVertices{1}{1}{dot}
        \foreach \v/\name/\anchor/\dx/\dy in
          {p1/u_4/west/5pt/0pt,p4/u_3/east/-5pt/0pt,
           p2/w_2/north/0pt/-5pt,p3/w_0/north/0pt/-5pt,
           xb/z/south/0pt/3pt,yb/u_1/north/0pt/-4pt,
           yr/w_3/south west/-2pt/4pt,yg/w_4/south east/2pt/4pt,
           xr/u_0/north east/2pt/-4pt,xg/u_2/north west/-2pt/-4pt,
           x/w_1/north/0pt/-5pt}{
          \node[vertex label,anchor=\anchor] at ([xshift=\dx,yshift=\dy]\v) {$\name$};
        }
      \end{tikzpicture}%
    }
  \end{tabular}
  \caption{The Gr\"otzsch graph in the Mycielski construction (left) and the
    Vega layout (right).}
  \label{fig:grotzsch-columns}
\end{figure}

The graph $\Vega_2-\{y,r_0\}$ is the Gr\"otzsch graph
(Figure~\ref{fig:vega}, far right). For this case, it is useful
to describe the Vega graph in a way that makes its cyclic symmetry
explicit. Start with the pentagon $u_0u_1u_2u_3u_4u_0$, with indices read
modulo $5$. For each $j\in\{0,1,2,3,4\}$, add a vertex $w_j$, called the
\emph{shadow} of $u_j$, and join it to $u_{j-1}$ and $u_{j+1}$. The five shadow vertices form an independent set.
Finally, add the \emph{apex} $z$ and join it to all five shadows.
These are all the edges.
Figure~\ref{fig:grotzsch-columns} shows this Mycielski construction~\cite{Mycielski}
of the Gr\"otzsch graph.

The correspondence with the Vega labelling is $z=x_{\blue}$ and
\[
 (u_0,\ldots,u_4)=(x_{\red},y_{\blue},x_{\green},g_0,r_1),
 \qquad
 (w_0,\ldots,w_4)=(b_1,x,b_0,y_{\red},y_{\green}).
\]
The pentagon in the Mycielski construction thus uses both border and
six-cycle vertices in the Vega drawing. Simultaneously shifting the indices of the $u_j$
and $w_j$ gives an automorphism fixing $z$. We use these rotations to choose
which pentagon class plays the role of the red border.

\begin{lemma}\label{prop:grotzsch}
Let $H$ be an $n$-vertex blow-up of the Gr\"otzsch graph
$\Vega_2-\{y,r_0\}$. If $\delta(H)>n/3$, then $H$ contains a sparse half.
\end{lemma}
\begin{proof}
Every shadow class can play the role of the centre $V_x$ after a rotation.
By Corollary~\ref{lem:criteria}, we may therefore assume that
$|V_{w_j}|>n/18$ for every $j$.
Choose an index $j$ as follows: if some pentagon class has order at least
$n/10$, choose such a class $V_{u_j}$; otherwise choose a smallest shadow
class $V_{w_j}$. Rotate so that the chosen index is $2$.

Shifting the indices in the displayed correspondence by $1$ gives a presentation
with $w_2$ playing the role of $x$. In this presentation the blue cycle
vertices are $z,u_2$, and~$|V_{w_1}|+|V_{w_3}|>n/9>5n/48$.
The total six-cycle slack is $|V_{w_2}|$ by~Fact~\ref{lem:cycle-counts}\textup{(\ref{item:degree-sum})}.
The four nonblue cycle classes therefore have total slack $|V_{w_2}|-s(z)-s(u_2)$.
If this is at most $n/18$, then \completioncase{case:big} applies. Hence assume
\[
 s(z)+s(u_2)<|V_{w_2}|-n/18.
\]

We first count the available vertices in
\[
 U=V_z\cup V_{u_2}\cup V_{u_0}\cup V_{u_4}.
\]
This set is the complement of the union of the neighbourhoods of $V_z$
and $V_{u_2}$. Their intersection consists of $V_{w_1},V_{w_3}$, so
inclusion--exclusion gives
\begin{equation}\label{eq:grotzsch-deficit}
 \begin{aligned}
  n/2-|U|
   &=n/6+s(z)+s(u_2)-|V_{w_1}|-|V_{w_3}|\\
   &<|V_{w_2}|+n/9-|V_{w_1}|-|V_{w_3}|
    <|V_{w_2}|.
 \end{aligned}
\end{equation}
The last inequality uses $|V_{w_1}|+|V_{w_3}|>n/9$.

If $|V_{u_2}|\ge n/10$, shift the indices in the displayed correspondence by $3$,
so that $V_{u_2}$ is the red border.
The blue cycle classes are $V_z,V_{u_4}$ and the green cycle classes are $V_{u_0},V_{w_2}$.
Together with the red border they form $U\cup V_{w_2}$, which has more
than $n/2$ vertices by~\eqref{eq:grotzsch-deficit}.
By~\eqref{eq:edge-sums}, this union has order
$2n/3-|V_{u_2}|-s_\blue-s_\green$, so
$s_\blue+s_\green<n/6-|V_{u_2}|\le n/15$.
Proposition~\ref{prop:class-bounds}\textup{(\ref{item:colour-order})} gives
$|V_z|\ge |V_{u_0}|$ and $|V_{u_4}|\ge |V_{w_2}|$,
so \completioncase{case:ordered} extends $V_{u_2}$ to a sparse half.

\begin{figure}[!htbp]
  \centering
  \vegaClassMarkerSizes
  \scalebox{0.90}{\begin{tabular}{@{}c@{\hspace{1cm}}c@{}}
    \raisebox{-.5\height}{%
      \begin{tikzpicture}[x=1cm,y=.90cm,font=\small,text=figInk,
        edge/.style={draw=black!22,line width=.45pt,line cap=round,line join=round},
        class label/.style={inner sep=.4pt,outer sep=0pt,fill=white}]
        \vegaClassMarkerSizes
        \grotzschColumnEdges
        \draw[draw=vhOutline,line width=1.05pt,line cap=round] (u4)
          .. controls (-1.07,-1.25) and (-1.07,1.25) .. (u0);
        \draw[draw=vhOutline,line width=.95pt,line cap=round,
          dash pattern=on 2.6pt off 1.9pt] (w2)--(z);
        \foreach \v in {u1,u3,w0,w1,w3,w4}{\vegaHalfMark{\v}{figInk}{0}}
        \vegaHalfHalos{vhOutline}{5.65pt}{u0,u2,u4,z}
        \vegaHalfHalos{vhSelection}{5.23pt}{u0,u2,u4,z}
        \vegaHalfHalos{vhOutline}{4.54pt}{w2}
        \vegaHalfHalos{vhSelection}{4.16pt}{w2}
        \foreach \v/\col in {u0/archiveRed,u2/archiveGreen,u4/archiveRed,z/archiveBlue}{
          \vegaHalfMark{\v}{\col}{1}}
        \vegaHalfMark{w2}{archiveBlue}{2}
        \node[class label,anchor=south east] at ([xshift=-4.2pt,yshift=3.6pt]u0)
          {$V_{u_0}$};
        \node[class label,anchor=west] at ([xshift=6.5pt,yshift=.2pt]u2) {$V_{u_2}$};
        \node[class label,anchor=north east] at ([xshift=-4.2pt,yshift=-3.6pt]u4)
          {$V_{u_4}$};
        \node[class label,anchor=south west] at ([xshift=3.6pt,yshift=3.8pt]w2)
          {$F_2\cap V_{w_2}$};
        \node[class label,anchor=west] at ([xshift=7pt]z) {$V_z$};
      \end{tikzpicture}%
    } &
    \raisebox{-.5\height}{%
      \begingroup
        \let\standardGrotzschClassLabels\vegaHalfClassLabels
        \def\vegaHalfClassLabels#1{%
          \standardGrotzschClassLabels{xb,xr,p1,p2}%
          \node[anchor=west,inner sep=.5pt,outer sep=0pt,fill=white]
            at ([xshift=7pt,yshift=-1pt]xg) {$V_{x_{\green}}$};}
      \vegaHalfPanel{1}{1}{2}{xb,xg,xr,p1}{p2}{}%
        {\draw[marked edge] (p1) .. controls (1.58,-.17) and (-.25,-.20) .. (xr);
         \draw[optional edge] (p2)--(xb);}{}%
      \endgroup
    } \\[2pt]
    {\small Gr\"otzsch labelling} & {\small Vega labelling}
  \end{tabular}}
  \vegaHalfLegend
  \caption{The case in which every pentagon class has size less than $n/10$.}
  \label{fig:half-grotzsch}
\end{figure}
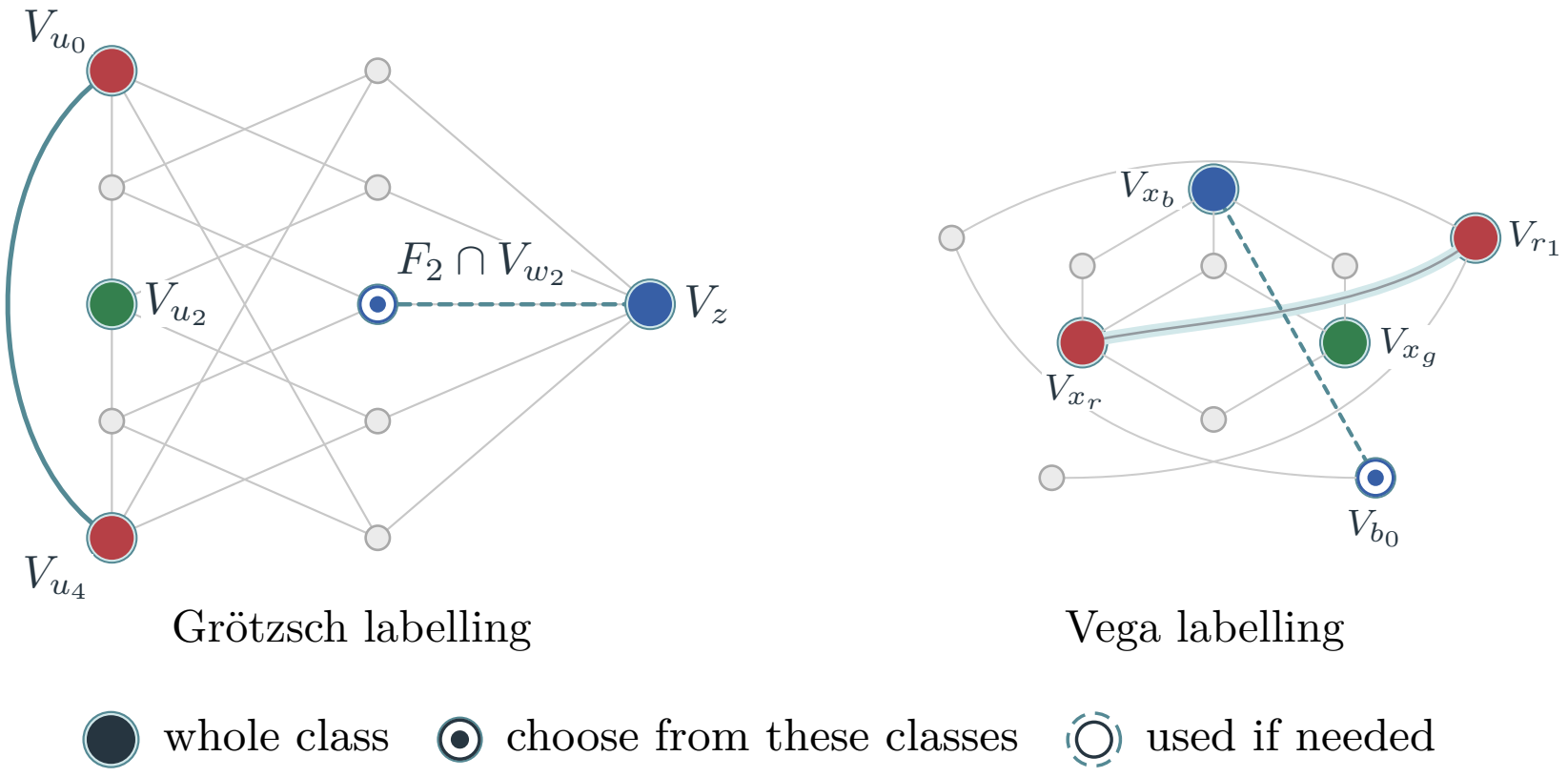

Otherwise, by our choice of index, every pentagon class has order less
than $n/10$ and $V_{w_2}$ is a smallest shadow class.
We now take the four classes in $U$ in full and complete them from $V_{w_2}$.
To check that they fit in a half, count the neighbourhoods of the five
pentagon classes. They count every vertex outside $V_z$ twice, so
$5n/3\le2(n-|V_z|)$ and $|V_z|\le n/6$. Hence $|U|<n/6+3n/10<n/2$.
Since $|U|$ is an integer, $|U|\le\lfloor n/2\rfloor$.
On the other hand, $|V_{w_1}|+|V_{w_3}|\ge2|V_{w_2}|$, so
\eqref{eq:grotzsch-deficit} gives
\[
 0\le\lfloor n/2\rfloor-|U|<n/9-|V_{w_2}|<n/18<|V_{w_2}|.
\]
Thus we can choose exactly the missing vertices from $V_{w_2}$.
Let $F_2$ be the resulting half
(Figure~\ref{fig:half-grotzsch}). Only the pairs $u_0u_4$ and $zw_2$
can contribute edges, so
\[
 e(F_2)=|V_{u_0}|\,|V_{u_4}|+|V_z|\,|F_2\cap V_{w_2}|
 <\frac{n^2}{100}+\frac{n^2}{108}<\frac{n^2}{50}. \qedhere
\]
\end{proof}

\begin{proof}[Proof of Theorem~\ref{thm:main}]
Lemma~\ref{prop:large} covers all Vega graphs of index at least three. At index
two the graphs have thirteen, twelve or eleven vertices. Lemma~\ref{prop:twelve}
covers $\Vega_2$ and $\Vega_2-y$, and hence we also
have~$\Vega_2-r_0\cong\Vega_2-y$. Lemma~\ref{prop:grotzsch} covers
$\Vega_2-\{y,r_0\}$. \qedhere
\end{proof}

\section{Concluding remarks}
\label{sec:concluding}

Theorem~\ref{thm:general} establishes Erd\H{o}s's sparse half conjecture for
triangle-free graphs $G$ with $\delta(G) > n/3$ and follows from
Theorem~\ref{thm:main}, which is proved by carefully exploring the structure of
Vega graphs. We believe a natural next step is to remove the minimum-degree
assumption from Theorem~\ref{thm:main}. More generally, does every graph
homomorphic to a Vega graph contain a sparse half? Bedenknecht, Reiher, Schacht
and the last author~\cite{BMRS} proved the corresponding statement for
Andr\'asfai graphs. This may lead to ideas to attack the conjecture of Erd\H{o}s
on sparse halves in its full generality.

\section*{Use of artificial intelligence}

The present paper builds on the authors' earlier work. C{\'e}sar Bispo's
master's dissertation~\cite[Chapter~3]{Bispo} developed a class-transfer
reduction to the Andr\'asfai case and a large-index approach using the
class-size estimates of~\cite{LPR}. The LAWCG contribution of Bispo,
Mendon\c{c}a, Mota and Parente~\cite{LAWCG} announced a vertex-deletion approach
based on a sequence of reductions, ending in a subgraph of an Andr\'asfai
blow-up, from which a sparse half can be transferred back. The ideas developed
in these works evolved into the proof presented here. Building on this, we
developed the strategy of taking a whole border and completing a half from the
four cycle classes of the other two colours. We used OpenAI's Codex with Astra
Ultra~6.2 to help simplify the vertex selections and edge-counting arguments,
which allow us to close the argument. We also used Codex to help in the
organisation and exposition of the proofs, and to prepare the TikZ figures.

\bibliographystyle{amsplain}
\bibliography{referencias_sparse_halves}

\end{document}